\documentclass[12pt]{amsart}

\usepackage[utf8]{inputenc}
\usepackage[english]{babel}

\usepackage{csquotes}
\usepackage{enumitem}
\usepackage{amsmath, amsthm, amsfonts, amssymb}
\usepackage{mathtools}
\usepackage[colorlinks=true, linkcolor=red, citecolor=green, backref=page]{hyperref}
\usepackage{color}
\usepackage{graphicx}
\usepackage[capitalise, noabbrev]{cleveref}
\usepackage{geometry}
\usepackage{marginnote}
\usepackage{tikz}
\usepackage{tikz-cd}
\usetikzlibrary{decorations.markings}
\usepackage{centernot}
\usepackage{chngcntr}
\usepackage{mathrsfs}
\usepackage{placeins}
\usepackage{stmaryrd}
\usepackage{multirow}

\usepackage{algorithmic}

\newcommand{\dd}{\mathrm{d}}

\newcommand\restr[2]{{
  \left.\kern-\nulldelimiterspace 
  #1 
  \vphantom{\big|} 
  \right|_{#2} 
  }}

\DeclareMathOperator{\im}{Im}

\DeclareMathOperator{\Ress}{Res}
\DeclareMathOperator*{\Res}{Res}
\newcommand{\Resi}{\underset{s = \sigma_{i,k}}{\Ress}^{\!\!\!(i)}}
\DeclareMathOperator{\ord}{ord}

\newcommand{\NN}{\mathbb{N}}
\newcommand{\ZZ}{\mathbb{Z}}
\newcommand{\QQ}{\mathbb{Q}}
\newcommand{\RR}{\mathbb{R}}
\newcommand{\CC}{\mathbb{C}}

\newcommand{\jump}{\vskip 2mm}

\numberwithin{equation}{section}

\theoremstyle{plain}
\newtheorem{theorem}{Theorem}
\newtheorem{proposition}{Proposition}
\newtheorem{lemma}{Lemma}
\newtheorem{corollary}{Corollary}

\theoremstyle{definition}

\newtheorem{remark}{Remark}
\newtheorem{example}{Example}
\AtBeginEnvironment{example}{\pushQED{\qed}}
\AtEndEnvironment{example}{\popQED\endexample}

\numberwithin{theorem}{subsection}
\numberwithin{proposition}{subsection}
\numberwithin{lemma}{subsection}
\numberwithin{corollary}{subsection}
\numberwithin{remark}{subsection}
\numberwithin{equation}{subsection}
\numberwithin{example}{subsection}

\newcounter{intro}

\newtheorem{intro-proposition}[intro]{Proposition}
\newtheorem{intro-corollary}[intro]{Corollary}
\newtheorem{intro-theorem}[intro]{Theorem}
\newtheorem{intro-question}[intro]{Question}
\crefname{intro-theorem}{Theorem}{Theorems}
\crefname{intro-proposition}{Proposition}{Propositions}
\crefname{intro-corollary}{Corollary}{Corollaries}
\crefname{intro-question}{Question}{Questions}

\title[Stratification by poles of the complex zeta function]{Stratification of \(\mu\)-constant plane branch families by poles of the complex zeta function}

\author[G. Blanco, R. G\'omez-L\'opez]{Guillem Blanco, Roger G\'omez-L\'opez}

\address{Departament de Matemàtiques\\
Univ. Politècnica de Catalunya\\
Av. Diagonal 647, Barcelona 08028, Spain; Centre de Recerca Matem\`atica (CRM), Bellaterra, Barcelona 08193, Spain.}
\email{guillem.blanco@upc.edu}

\address{Departament de Matemàtiques\\
Univ. Politècnica de Catalunya\\
Av. Diagonal 647, Barcelona 08028, Spain.}
\email{roger.gomez.lopez@upc.edu}

\begin{document}

\begin{abstract}
We provide an explicit expression for the stratification of \(\mu\)-constant families of plane branches by the poles of the complex zeta function of a singularity. As a consequence, we prove a result about the constructibility and rationality of the stratification of the base spaces by this invariant. Additionally, we obtain similar results for the stratification by the Bernstein--Sato polynomial, in the case of pairwise different monodromy eigenvalues.
\end{abstract}

\maketitle

\renewcommand\thesubsection{\arabic{subsection}}

\subsection{Introduction} \label{sec:introduction}

Studying the behavior of geometric invariants in nicely behaved families of varieties is a central problem in algebraic geometry. The problem of interest in this context is whether the geometric invariant stays constant as we move over the base or if, on the other hand, it jumps or drops. In the presence of a semicontinuity property, the latter problem is split into two different, yet related, questions. The first is regarding the generic behavior, i.e. outside a Zariski open set in the base, of the invariant. The second is to describe and study the stratification of the base space by the values of the invariant. This work is concerned with the last question.

\jump

The invariant under study will be the poles of the complex zeta function of a singularity and, under some extra assumptions, also the roots of the Bernstein--Sato polynomial; while the varieties will be plane irreducible curves in a topologically constant family. The main result is an explicit geometric description of the strata, i.e. the subsets of the parameter space on which the poles are constant, from a resolution of singularities. As a consequence, we can prove the constructibility of the strata and the fact that they are defined over \(\QQ\), if the starting equation has rational coefficients.

\jump

For \(k = \RR\) or \(k = \CC\), given a non-constant polynomial \(f \in k[x_1, \dots, x_n]\), the Archimedean zeta function of the singularity defined by \(f\) is the family of distributions
\[
Z_{f}(s; \varphi) = \int_{k^n} |f(x)|_{k}^s\, \varphi(x) |\dd x|_{k}, \qquad \operatorname{Re}(s) > 0,
\]
where \(\varphi \in \mathcal{C}^\infty_{c}(k^n)\). Here, \(|f|_\RR = |f|\), \(|f|_{\CC} = |f|^2\), and \(|\dd x|_{k}\) is the normalized Haar measure on \(k^n\). The Archimedean zeta function extends meromorphically \cite{BG69,Ati70} to the whole complex plane, and it is related to many invariants of singularities: eigenvalues of local monodromy \cite{Bar84}, multiplier ideals \cite{ELSV04}, spectral numbers \cite{BS05}, roots of the Bernstein--Sato polynomial \cite{Ber72}, Hodge ideals \cite{DLY24}, etc. For the non-Archimedean version, also known as Igusa's local zeta function, see \cite{Den91}. 

\jump

For \(\mu\)-constant families of plane curves, the topological type of the fibers stays constant, while the poles of the complex zeta function are analytic invariants that, due to their relation with the local monodromy eigenvalues, can only change within their class modulo \(\ZZ\). For plane irreducible curves, the first natural problem of determining the generic behavior of the poles in a \(\mu\)-constant family was solved in \cite{Bla19} by the first author. This problem is related to Yano's conjecture, solved in \cite{Bla21}, which predicted the generic behavior of the roots of the Bernstein--Sato polynomial of irreducible plane curves in \(\mu\)-constant families. The study of the stratification has remained an open problem. Our first main result is the following.

\begin{intro-theorem}[\cref{thm:residue-formula}] \label[intro-theorem]{thm:A}
    Let \(f_t : (\CC^2, \mathbf{0}) \longrightarrow (\CC, 0) \) be a \(\mu\)-constant family of plane branches. For each non-resonant candidate pole \(\sigma\), we have the equality of distributions
    \begin{equation} \label{eq:intro-residue-formula}
        \Res_{s = \sigma} f_t^s = \sum_{\sigma_{i, k} = \sigma} B_i \!\! \sum_{0 \leq |\alpha|, |\beta| \leq k} \!\! A_{i, \alpha} \overline{A}_{i, \beta}\, \delta^{(\alpha, \beta)}_{\mathbf{0}},
    \end{equation}
    where \(B_i \in \CC\{t, \overline{t}\}\) is a unit if \(E_i\) is a rupture divisor and zero otherwise, and \(A_{i, \gamma} \in \CC\{t\}\) with \(\gamma \in \NN^2\).
\end{intro-theorem}

For the definition of the candidate poles \(\sigma_{i, k}\), and the notions of non-resonant or non-geometric candidate see \cref{sec:zeta-function,sec:topological}. The main obstructions to extract the equations for the strata from the expression of the residue in \eqref{eq:intro-residue-formula} are the potential cancellations in the summation. A careful study of the sign of the terms \(B_i\), see \cref{sec:stratification}, gives our second main result.

\begin{intro-theorem}[\cref{thm:theorem-1}] \label[intro-theorem]{thm:B}
    Let \(f_t, t \in D,\) be a \(\mu\)-constant family of plane branches. The strata of the parameter space \(D\) by the poles of the complex zeta function of \(f_t\) are analytically constructible sets given by the equations \(A_{i, \alpha}(t)\) from \eqref{eq:intro-residue-formula} associated to non-resonant non-geometric candidate poles at the rupture divisors of a minimal embedded resolution of the family. Moreover, if \(f_t\) is defined over \(\QQ\{t\}\), resp. \(\QQ[t]\), then the stratification is defined over \(\QQ\{t\}\), resp. \(\QQ[t]\).
\end{intro-theorem}

What makes the case of plane irreducible curves amenable to studying the complex zeta function and its analytic continuation is the type and configuration of exceptional divisors that appear in a minimal embedded resolution. Due to this fact, it is possible to explicitly compute the residue of \(Z_{f}(s; \varphi)\) at all the poles \cite{Bla19}. For non-irreducible plane curves, the residues are not known explicitly in general.

\jump

The Bernstein--Sato polynomial is the monic polynomial of minimal degree in \(\CC[s]\) satisfying the functional equation
\[
P(s) \cdot f^{s+1} = b_{f}(s) f^s,
\]
where \(P(s) \in \mathcal{D}_{k^n}[s]\) is a polynomial in the variable \(s\) with coefficients differential operators in \(\mathcal{D}_{k^n}\). The relation of the complex zeta function with the Bernstein--Sato polynomial is well-known, see \cref{sec:bernstein-sato}. Under certain extra topological hypothesis on the family, namely that the eigenvalues of the local monodromy are pairwise different, the stratification of the base space by both invariants coincides, so we obtain the analogue of \cref{thm:B} for the stratification by the Bernstein--Sato polynomial.

\begin{intro-corollary}[\cref{cor:corollary-2}] \label[intro-corollary]{cor:C}
    Let \(f_t, t \in D,\) be a \(\mu\)-constant family of plane branches such that the eigenvalues of the monodromy are pairwise different. The strata of the parameter space \(D\) by the roots of the Bernstein--Sato polynomial \(b_{f_t, \mathbf{0}}(s)\) are analytically constructible sets given by the equations \(A_{i, \alpha}(t)\) from \eqref{eq:intro-residue-formula} associated to non-resonant non-geometric candidate poles at the rupture divisors of a minimal embedded resolution of the family. Moreover, if \(f_t\) is defined over \(\QQ\{t\}\), resp. \(\QQ[t]\), the stratification is defined over \(\QQ\{t\}\), resp. \(\QQ[t]\).
\end{intro-corollary}

\jump

First examples of a stratification of the parameter space of a family by the roots of the Bernstein--Sato polynomial were obtained in \cite{Kato81, Kato82}, for the particular case of \(\mu\)-constant families of irreducible plane curves with a single Puiseux pair, that is, semi-quasi-homogeneous families of irreducible plane curves. For this particular kind of singularities a general method is described in \cite{CN87}. Similar to the techniques introduced here, the method in \cite{CN87} is also analytic and involves transcendental integrals.

\jump

For arbitrary families of singularities, determining the stratification in the base of a family by the Bernstein--Sato polynomial is a hard problem that is wide open. Constructibility was established in \cite{Ley01} by an algorithmic approach based on Gröbner bases in the ring of differential operators; however, explicit stratifications are rarely computable in practice.

\jump

In contrast, our method does not involve any Gr\"obner basis computation and only relies on the minimal embedded resolution of plane curves, which is easy to determine. This allows us to compute involved examples with ease using basic functionalities of a computer algebra system. This work concludes, see \cref{sec:example}, with an interesting example of a stratification of a \(\mu\)-constant family of irreducible plane curves obtained using our results.

\jump

\textbf{Acknowledgments:} The authors would like to thank Maria Alberich-Carrami\~nana and Josep \`Alvarez Montaner for many fruitful discussions during the development of this work. The first author is supported by Grant PID2024-159412NA-I00 funded by MICIU/AEI/10.13039/501100011033 and ERDF/EU, by the Start-up Grant Rubio de Francia 2024 from Fundaci\'on BBVA--RSME, and by the Severo Ochoa and Mar\'ia de Maeztu Program for Centers and Units of Excellence in R\&D (project CEX2020-001084-M). The second author is supported by a Joan Or\'o predoctoral grant (2024 FI-1 00585) from the Departament de Recerca i Universitats de la Generalitat de Catalunya, and by Grant PID2023-146936NB-I00 funded by MICIU/AEI/10.13039/501100011033 and ERDF/EU. This work was also supported by the Generalitat de Catalunya, Departament de Recerca i Universitats, through AGAUR grant 2025 SGR 00878 (GEOMVAP).

\subsection{Plane branches} \label{sec:plane-curves}

Let \(f \in \CC\{x, y\}\) be a holomorphic function defining a germ of a plane curve \((C, \mathbf{0})\). Throughout this work we will always assume that the curves considered are reduced, but not necessarily irreducible. Let \(\pi : Y \longrightarrow \CC^2\) be the minimal embedded resolution with
\[
F_\pi = \sum_{i \in I} N_i E_i, \qquad K_{Y/\CC^2} = \sum_{i \in I} (\nu_i - 1) E_i,
\]
being the total transform and relative canonical divisor, respectively. The numbers \((N_i, \nu_i)\) are typically called the resolution data. It is well known that such a minimal embedded resolution is unique, and that two plane curves with the same topological type have minimal embedded resolutions with the same resolution data and relative positions between exceptional curves. For plane curves, it is important to distinguish those exceptional divisors that intersect three or more divisors, the rupture divisors.

\jump

When \((C, \mathbf{0})\) is irreducible, we usually call it a plane branch. Let \(\mathcal{O}_{C, \mathbf{0}}\) be the local ring of \((C, \mathbf{0})\). Any parametrization of \((C, \mathbf{0})\) induces an injection \(\mathcal{O}_{C, \mathbf{0}} \hookrightarrow \CC\{t\}\). The semigroup \(\Gamma \subseteq \ZZ_{\geq 0}\) associated with \((C, \mathbf{0})\) is
\[
\Gamma = \{ \ord_t (s) \in \ZZ_{\geq 0}\ |\ s \in \im(\mathcal{O}_{C, \mathbf{0}}) \setminus \{0\} \}.
\]
Since \((C, \mathbf{0})\) is irreducible there exists a minimum integer \(c \in \ZZ_{\geq 0}\), the conductor of \((C, \mathbf{0})\), such that \(t^c \cdot \CC\{t\} \subseteq \mathcal{O}_{C, \mathbf{0}}\). In other words, any integer in \([c, \infty)\) belongs to \(\Gamma\), and \(\ZZ_{\geq 0} \setminus \Gamma\) is finite. Consequently, it is always possible to find a minimal generating set \(\{ \overline{\beta}_0, \overline{\beta}_1, \dots, \overline{\beta}_g\}\) of \(\Gamma\), that is, \( \overline{\beta}_0, \dots, \overline{\beta}_g \) are the minimal integers such that \(\overline{\beta}_i \not\in \langle \overline{\beta}_0, \overline{\beta}_1, \dots, \overline{\beta}_{i-1} \rangle \), for \(i = 1, \dots, g\), and with \( \overline{\beta}_0 < \overline{\beta}_1 < \cdots < \overline{\beta}_g \).

\jump
Define \(e_i = \gcd(\overline{\beta}_0, \dots, \overline{\beta}_i)\), for \(i = 0, \dots, g\), so that \(e_0 = \overline{\beta}_0\) is the multiplicity of \((C, \mathbf{0})\), and \(n_i = e_{i-1}/e_i\), \(\overline{m}_i = \overline{\beta}_i / e_i\) for \(i = 1, \dots, g\), with the conventions that \(n_0 = 0, \overline{m}_0 = 1\). The semigroup generators can be recursively computed by the following formula \cite[\S II.3]{Zar86},
\[
    \overline{\beta}_i = e_i (n_i n_{i-1} \overline{m}_{i-1} + q_i) , \quad i = 2, \dots, g,
\]
and \(\overline{\beta}_1 = e_1 q_1 \). Here, \((n_i, q_i)\) are pairs of integers known as the Puiseux pairs of \((C, \mathbf{0})\). The conductor \( c = c(\Gamma) \) of \( \Gamma \) can also be computed from the numerical data introduced above, see \cite[\S II.3]{Zar86},
\[
    c(\Gamma) = n_g \overline{\beta}_g - m_g - (e_0 - 1),
\]
where \(m_i = n_i m_{i-1} + q_i\), for \(i = 1, \dots, g\), and \(m_0 = 0\). The pairs \((m_i, n_i)\) are usually called characteristic pairs. For semigroups of plane branches one has the property that \( n_i \overline{\beta}_i \in \langle \overline{\beta}_0, \overline{\beta}_1, \dots, \overline{\beta}_{i-1} \rangle \). In particular, any \( \gamma \in \Gamma \) has a unique expression \( \gamma = \gamma_0 \overline{\beta}_0 + \cdots + \gamma_g \overline{\beta}_{g} \) with \(\gamma_0 \geq 0\), \( 0 \leq \gamma_i < n_i, i = 1, \dots, g \), see \cite[Lemma 2.2.1]{TeiApp86}. 

\jump

A singular plane branch has exactly \(g \geq 1\) rupture divisors ordered by the resolution process. If \(E_{j_i}\) denotes the \(i\)-th rupture divisor in a minimal embedded resolution of a plane branch, the numerical data \((N_{j_i}, \nu_{j_i})\) can be expressed in terms of the semigroup in the following way,
\[
    N_{j_i} = n_i \overline{\beta}_i, \qquad \nu_{j_i} = m_i + n_1 \cdots n_i.
\]
Similarly, if \(E_{i_1}\) and \(E_{i_2}\) are the divisors intersecting \(E_{j_i}\) and preceding it in the resolution, we have the following expression for their multiplicities:
\[
N_{i_1} = a_i \overline{\beta}_i, \qquad N_{i_2} = (c_i n_{i-1} \overline{m}_{i-1} + d_i)e_{i-1},
\]
with \(a_i, b_i, c_i, d_i\) positive integers satisfying \(a_i q_i - n_i b_i = - 1\) and \(n_i d_i - q_i c_i = -1\), see \cite[\S 4.2]{Bla19}.

\subsection{\texorpdfstring{\(\mu\)}{μ}-constant families}

A family of plane curves is a holomorphic function \(F : B \times D \longrightarrow \CC\), where \(B \subset \CC^2\) is a ball centered at \(\mathbf{0}\) and \(D \subset \CC^m\) is a disk or polydisk centered at \(\mathbf{0}\), together with a holomorphic section \(\sigma : D \longrightarrow X = \{F(x, y, t) = 0\}\) of the projection \(X \longrightarrow D\) such that each germ \((X_t, \sigma(t))\) is reduced and singular. Denote \(f_t = F(\cdot, \cdot, t)\) and \(X_t = \{f_t = 0\}\). If all germs \((X_t, \sigma(t)), t \in D,\) are irreducible, we will call \(F : B \times D \longrightarrow \CC\) a family of plane branches. A family will be called \(\mu\)-constant if the Milnor numbers \(\mu(f_t, \sigma(t))\) are independent of \(t \in D\).

\jump

A family \(F : B \times D \longrightarrow \CC\) is equiresoluble along \(\sigma\), that is, admits a simultaneous embedded resolution, if there is a proper birational morphism
\[
    \pi : Z = Z_N \xrightarrow{\pi_N} Z_{N-1} \to \cdots \xrightarrow{\pi_1} Z_0 = B \times D,
\]
such that
\begin{enumerate}[label=(\roman*)]
    \item the total transform \(\pi^{-1}(X) = E_1 \cup \cdots \cup E_N \cup \widetilde{X}\) is a divisor with relative normal crossings over \(D\);
    \item for every \(t \in D\), the restriction \(\pi_t : Z_t \longrightarrow B \times \{t\}\) is an embedded resolution of \((X_t, \sigma(t))\);
    \item the centers of the blow-ups are given by images of sections \(D \longrightarrow Z_j\), with \(\sigma(D)\) being the first center.
\end{enumerate}
After possibly shrinking \(B\) and \(D\), a family of plane curves is equiresoluble if and only if it is a \(\mu\)-constant family, see \cite[Cor. \S II.2.68]{GLS07}. In particular, all germs \((X_t, \sigma(t))\) are equisingular. Moreover, the equiresolution can be chosen such that every \(\pi_t\) is the minimal embedded resolution of \((X_t, \sigma(t))\).

\jump

In the rest of this work we will assume without loss of generality that the section is just \(\sigma(t) = (0, 0, t)\), that is, \(\mathbf{0}\) is a singular point of \(X_t\), for all \(t \in D\). Notice also that, by conservation of the Milnor number, see \cite[\S I.2]{GLS07}, after shrinking \(B\) and \(D\), \(\sigma(t)\) is the only singular point of \(X_t\) in \(B\), so the section is uniquely determined by \(F\).

\subsection{The complex zeta function} \label{sec:zeta-function}

Let \(f \in \CC\{x\}\) be a holomorphic function defined on a neighborhood \(U\) of the origin \(\mathbf{0} \in \CC^n\). Consider the space \(\mathcal{C}_c^\infty(U)\) of smooth functions \(\varphi : U \longrightarrow \CC\) with compact support as a set of test functions. The complex zeta function \(Z_f(s)\) of \(f\) is the parametric family of distributions \(f^s : \mathcal{C}^\infty_c(U) \longrightarrow \CC,\) defined by the pairing
\[ Z_f(s; \varphi) := \langle f^s, \varphi \rangle = \int_U |f(x)|^{2s} \varphi(x, \bar{x})\, \dd x \dd \bar{x}, \qquad \operatorname{Re}(s) > 0. \]
As a function of \(s\), \(f^s\) is holomorphic since we can differentiate under the integral sign and obtain a well-defined distribution. The meromorphic continuation to the whole complex plane is a straightforward application of the existence of embedded resolutions of singularities, see \cite{BG69}. Let \(\pi : Y \longrightarrow U\) be an embedded resolution of \(\{f = 0\}\), let \(\{U_\alpha\}_{\alpha \in \Lambda}\) be a cover of \(Y\) by coordinate charts, and let \(\{\eta_{\alpha}\}_{\alpha \in \Lambda}\) be a partition of unity subordinate to this open cover. Then,
\begin{equation} \label{eq:zeta-function-resolution}
\begin{split}
\langle f^s, \varphi\rangle & = \int_Y |\pi^* f|^{2s} (\pi^* \varphi)\, \dd \pi \dd \bar{\pi} = \sum_{\alpha \in \Lambda} \int_{U_\alpha} |\pi^* f|^{2s} (\pi^* \varphi)\eta_{\alpha}\, \dd \pi \dd \bar{\pi} \\
& = \sum_{\alpha \in \Lambda} \int_{U_{\alpha}} \prod_{i} |x_{i}|^{2(N_i s + \nu_i - 1)}\, |u_{\alpha}(x)|^{2s} |v_{\alpha}(x)|^{2} \varphi_{\alpha}(x)\, \dd x \dd \bar{x},
\end{split}
\end{equation}
where the coordinates on \(U_\alpha\) are chosen so that \(E_i \cap U_\alpha = \{x_i = 0\}\), \(u_\alpha, v_\alpha\) are nowhere-vanishing holomorphic functions on \(U_{\alpha}\), and \(\varphi_{\alpha} = (\varphi \circ \pi) \eta_{\alpha}\). 

\jump

One says that \(f^s\) has a pole at \(s = \sigma\) if \(\sigma\) is a pole of \(\langle f^s, \varphi \rangle\), for some \(\varphi \in \CC_c^\infty(U)\). A set of candidate poles for \(f^s\) can be described in terms of the resolution data of \(\pi : Y \longrightarrow U\). Namely, extending the notation for embedded resolutions defined in \cref{sec:plane-curves} to arbitrary dimension,
\begin{equation} \label{eq:candidate-poles}
     \textrm{Poles}\, Z_f(s) \subseteq \left\{ -\frac{\nu_i + k}{N_i}\ \bigg|\ i \in I, k \in \ZZ_{\geq 0} \right\}.
\end{equation}
In general there are many more candidates than actual poles. Understanding which candidates are actual poles is still an open question. For the particular case of plane curves, this problem is studied in \cite{Bla19}.

\jump

Let \(\sigma \in \QQ_{<0} \) be a candidate pole from the set \eqref{eq:candidate-poles}. Define the distributional residue \(\operatorname{Res}_{s = \sigma} f^s\) of \(f^s\) at \(\sigma\) as the distribution defined by \(\operatorname{Res}_{s = \sigma} \langle f^s, \varphi \rangle, \varphi \in \CC_c^\infty(U)\). It is not hard to see that it is supported in the set \(\{f = 0\}\). When using resolution of singularities to analytically continue \(f^s\), if we fix a candidate \(\sigma_{i, k} = -{(\nu_i + k)}/{N_i}\), for some divisor \(E_i\), it is useful to define the residue of \(f^s\) at \(\sigma_{i, k}\) along \(E_i\) as
\begin{equation} \label{eq:residue-divisor}
    \Resi \langle f^s, \varphi \rangle = \frac{-2\pi \imath}{N_i (k!)^2}\sum_{\alpha \in \Lambda} \int_{U_{\alpha} \cap E_i} \prod_{j \neq i} |x_j|^{2\epsilon_{j, k}} \restr{( \partial_{x_i}^k \partial_{\bar{x}_i}^k \Phi_\alpha(x; \sigma_{i, k}))}{E_i} \dd x_{\hat{i}} \dd \bar{x}_{\hat{i}},
\end{equation}
where \(\Phi_\alpha(x; s) = |u_\alpha|^{2s} |v_\alpha|^2 \varphi_{\alpha}\), and \(\dd x_{\hat{i}}\) denotes \(\dd x_1 \wedge \cdots \wedge \widehat{\dd x_i} \wedge \cdots \wedge \dd x_n\). The distribution \(\Res^{(i)}_{s = \sigma_{i, k}} f^s\) is supported in \(\pi(E_i)\). For all \(E_j\) intersecting \(E_i\), the numbers 
\begin{equation} \label{eq:residue-numbers}
\epsilon_{j, k} = N_j \sigma_{i, k} + \nu_{j} - 1 \in \QQ,
\end{equation}
are called residue numbers; the dependence on \(E_i\) is omitted since it will be clear from the context. A candidate \(\sigma_{i, k}\) associated to a divisor \(E_i\) is called non-resonant if \(\epsilon_{j, k} \not\in \ZZ\), for all \(E_j\) intersecting \(E_i\). 
Similarly, a candidate \(\sigma\) is called non-resonant if \(\sigma_{i, k}\) is non-resonant for every \(i, k\) with \(\sigma_{i,k} = \sigma\). In \eqref{eq:residue-divisor} one must understand each integral in the summation as the analytic continuation of a function of \(s\) evaluated at \(\sigma_{i, k}\) since, as written, the integrals might not be convergent.

\jump

We say that \(\sigma\) is a simple candidate pole if no two intersecting divisors \(E_i, E_j\) have \(\sigma\) among their candidates. Equivalently, \(\epsilon_{j, k} \not\in \ZZ_{< 0}\) for every \(i, k\) with \(\sigma_{i, k} = \sigma\) and every \(E_j\) meeting \(E_i\). Otherwise, the residue along \(E_i\) from \eqref{eq:residue-divisor} might blow up. Note that non-resonant candidates are simple. If \(\sigma\) is a simple candidate pole, one has the equality 
\[
    \Res_{s = \sigma} f^s = \sum_{\sigma_{i, k} = \sigma} \Resi f^s.
\]
In particular, \(\Res_{s = \sigma_{i, k}} f^s = \Res^{(i)}_{s = \sigma_{i, k}} f^s\) when \(E_i\) is the only divisor having \(\sigma\) as a candidate. In terms of a Laurent series expansion centered at \(s = \sigma\),
\[
\frac{a_{-r}}{(s - \sigma)^r} + \cdots + \frac{a_{-2}}{(s - \sigma)^2} + \frac{a_{-1}}{s - \sigma} + a_0 + a_1(s - \sigma) + \cdots,
\]
\eqref{eq:residue-divisor} computes the value at \(s = \sigma\) of \((s - \sigma) \langle f^s, \varphi \rangle = a_{-r}(s - \sigma)^{-(r - 1)} + \cdots + a_{-1} + \cdots \), which is finite, and equal to \(a_{-1}\), only if the pole is simple. If \(f\) defines a plane branch, it is known that \(\Res_{s = \sigma}^{(i)} f^s\) is non-zero when \(E_i\) is a rupture divisor and \(\sigma_{i, k}\) is non-resonant, see \cite{Bla19}. 

\subsection{Topological poles of the complex zeta function} \label{sec:topological}

Let \(f \in \CC\{x, y\}\) be a holomorphic function defining a plane branch \((C, \mathbf{0})\). In general, the poles of \(Z_{f}(s)\) depend on the analytic type of \((C, \mathbf{0})\), and not only on its topological type. However, it is possible to give a set of poles of \(Z_{f}(s)\), described in terms of the resolution data of the minimal embedded resolution, that depends only on the topological type of \((C, \mathbf{0})\).

\jump

We will say that \(\sigma\) is a topological pole of the complex zeta function if \(\sigma\) is a pole of \(Z_{h}(s)\), for every plane branch \((h^{-1}(0), \mathbf{0})\) in the topological class of \((C, \mathbf{0})\). A candidate pole \(\sigma\) for \(f^s\) will be called geometric if \(\sigma = \sigma_i(g)\), where 
\[
    \sigma_i(g) = - \frac{\nu_i + v_i(g)}{N_i},
\]
for some \(g \in \mathcal{O}_{\CC^2, \mathbf{0}} \setminus \{0\}\) and \(i \in I\). Here \(v_i(g)\) denotes the order of vanishing of \(\pi^*g\) along \(E_i\). Notice this is equivalent to \(\sigma_{i}(g) = \sigma_{i, k} \) with \(k \in \Gamma_i\), where \(\Gamma_i\) is the semigroup of the divisorial valuation of \(E_i\). We will say that \(\sigma_{i, k}\) is geometric if \(k \in \Gamma_i\). In particular, for \(k \geq c(\Gamma_i)\) all candidates are geometric and that if \(\sigma_{i,k}\) is geometric, so is \(\sigma_{i,k} - 1 = \sigma_{i, k + N_i}\), since \(N_i = v_i(f) \in \Gamma_i\). In other words, there are finitely many non-geometric candidate poles.

\jump

The non-resonant geometric poles at rupture divisors will give a set of topological poles of the complex zeta function. The following result, which is a straightforward application of the results in \cite{Bla19}, gives a first partial justification of this fact; the full proof will follow from \cref{thm:theorem-1} in \cref{sec:stratification}.

\begin{proposition} \label{prop:topological-poles}
    Let \(\sigma_i(g)\) be a non-resonant geometric candidate pole associated to a rupture divisor \(E_i\). Then, \(\Res^{(i)}_{s = \sigma_i(g)} h^s \neq 0\), for all branches \((h^{-1}(0), \textbf{0})\) in the topological class of \((C, \mathbf{0})\). In particular, \(\sigma_i(g)\) is a topological pole if it is only contributed by \(E_i\).
\end{proposition}

\begin{proof}
Let \((h^{-1}(0), \mathbf{0})\) be any plane branch in the topological class of \((C, \mathbf{0})\). Set \(v = v_i(g)\). Since the semigroup of the divisorial valuation \(v_i\) is a topological invariant, for each \(h\) there is \(g_h \in \mathcal{O}_{\CC^2, \mathbf{0}}\) with \(v_i(g_h) = v\), computed on the resolution of \(\{h = 0\}\), whose strict transform does not meet \(E_i\). For instance, \(g_h\) can be a product of maximal contact curves for the valuation of \(E_i\). Replacing \(g\) by \(g_h\) changes neither \(\sigma_i(g)\) nor the hypothesis. For simplicity, we keep denoting the resulting element \(g\).

\jump

Consider the distribution \(h^s |g|^2\) given by
\[
\langle h^s |g|^2, \varphi \rangle = \langle h^s, |g|^2 \varphi \rangle = \int_{\CC^2} |h(x)|^{2s} |g(x)|^2 \varphi(x, \bar{x}) \dd x \dd \bar{x}.
\]
Since \(|g|^2 \varphi\) is a test function, the integral is convergent for \(\operatorname{Re}(s) > 0\), and one can apply the same argument as above to construct its meromorphic continuation. In this case, since \(h\) and \(f\) are equisingular, they have the same resolution data, and the candidate poles are of the form
\[
    -\frac{\nu_j + v_j(g) + k}{N_j}, \quad k \in \ZZ_{\geq 0}, \quad j \in I.
\]
Let \(E_{i_1}, E_{i_2}, E_{i_3}\) be the three components meeting \(E_i\), with \(E_{i_1}, E_{i_2}\) preceding \(E_i\) in the resolution. Denote the residue numbers in this setting as \( \epsilon_{j, g} = N_{i_j} \sigma_i(g) + \nu_{i_j} + v_{i_j}(g) - 1,\) for \(j = 1, 2, 3\). The residue \(\Res^{(i)}_{s = \sigma_i(g)} \langle h^s, |g|^2 \varphi \rangle\) along \(E_i\) reduces, up to a non-zero constant, to a single integral
\begin{equation} \label{eq:I-integral}
R(\epsilon_{1,g}, \epsilon_{3,g}) = \int_{\CC} |y|^{2\epsilon_{1,g}} |1 - \lambda y|^{2\epsilon_{3,g}} \dd y \dd \bar{y}.
\end{equation}
Notice that the residue depends on the equation \(h\) only through the intersection point \(y = \lambda^{-1}\) of \(E_i\) and \(E_{i_3}\). The analytic continuation of the integral in \eqref{eq:I-integral} equals
\begin{equation} \label{eq:I-Gamma}
R(\epsilon_{1,g}, \epsilon_{3,g}) = -2 \pi \imath |\lambda|^{-2(\epsilon_{1, g} + 1)}\frac{\Gamma(\epsilon_{1,g} + 1) \Gamma(\epsilon_{2,g} + 1)\Gamma(\epsilon_{3,g} + 1)}{\Gamma(-\epsilon_{1,g})\Gamma(-\epsilon_{2,g})\Gamma(-\epsilon_{3,g})},
\end{equation}
see \cite[Prop. 5.10]{Bla19}, where we used that \(\epsilon_{1,g} + \epsilon_{2,g} + \epsilon_{3,g} + 2 = 0\) by the choice of \(g = g_h\). From the hypothesis it follows that \(\epsilon_{1,g}, \epsilon_{2,g}, \epsilon_{3,g} \not\in \ZZ\), hence \eqref{eq:I-Gamma} is non-zero. Therefore, the residue of \(\langle h^s , |g|^2 \varphi \rangle\) at \(s = \sigma_{i}(g)\) along \(E_i\), and hence that of \(h^s\), is non-zero. In particular, \(h^s\) has a pole at \(\sigma_{i}(g)\) if \(\sigma_{i}(g)\) is only contributed by \(E_i\).
\end{proof}

\subsection{Residue formula} \label{sec:residue-formula}

Let \(F : B \times D \longrightarrow \CC \) be a \(\mu\)-constant family of plane branches. The goal of this section is to obtain an expression for the residues of \(f_t^s\) as distributions depending on the parameter \(t\), supported at the origin, and with coefficients that are symmetric with respect to the holomorphic and anti-holomorphic parts. 

\jump

Let \(\pi_t\) be a resolution of \((X_t, \mathbf{0})\) coming from a simultaneous minimal embedded resolution of the family \(F\). Let \(\sigma = \sigma_{i, k}, i \in I, k \in \ZZ_{\geq 0}\), be a candidate pole contributed by the exceptional divisor \(E_i\). Since we are in the plane curve case, the exceptional divisors are always isomorphic to \(\mathbb{P}^1_{\CC}\). 

\jump

Assume \(E_i\) is a rupture divisor and choose coordinates \((x, y)\) on the chart so that \(E_i = \{x = 0\}, E_{i_1} = \{y = 0\}, E_{i_3} = \{y = \lambda^{-1}\}\), and \(E_{i_2}\) lies at \(y = \infty\). Modulo a constant, we can assume that \(u(0, y) = (1 - \lambda y)^{N_{i_3}}\), and \(v(0, y) = (1 - \lambda y)^{\nu_{i_3}-1}\), for some \(\lambda \in \CC\{t\}^*\). Since one chart covers \(E_i\) minus a point, the residue of \(f_t^s\) at \(\sigma_{i, k}\) along \(E_i\) from \eqref{eq:residue-divisor} can be expressed as the analytic continuation of the integral
\begin{equation} \label{eq:integral-residue2}
    \Resi \langle f^s_t, \varphi \rangle = \frac{-2 \pi \imath}{(k!)^2 N_i} \int_{\CC} |y|^{2 \epsilon_{1, k}} \restr{(\partial_{x}^k \partial_{\bar{x}}^k \Phi(\sigma_{i, k}))}{(0, y, 0, \bar{y})} \dd y \dd \bar{y},
\end{equation}
where now \(\Phi(s) = |u|^{2s} |v|^{2} \pi^* \varphi\). We start by computing the holomorphic derivatives of \(\Phi\). For this we need some notation. For any \(n\)-tuple \(g_1, \dots, g_n\) of differentiable functions, any integer \(m \geq 0\), and \(\alpha \in \NN^n\) such that \(|\alpha| \leq m\), denote
\[
P^n_{m, \alpha}(g_1, \dots, g_n) := B^n_{m, \alpha}(\partial_x g_1, \dots, \partial_x^{m-|\alpha|+1} g_1, \dots, \partial_x g_n, \dots, \partial_x^{m-|\alpha|+1} g_n),
\]
where \(B^n_{m, \alpha}\) is the generalized partial exponential Bell polynomial in \(n (m - |\alpha| + 1)\) variables. Then, if \(z_1, z_2\) denote the coordinates in \((\CC^2, \mathbf{0})\),
\begin{equation*}
\begin{split}
\partial_x^k \Phi & = \bar{u}^s \bar{v}\, \partial_x^k (u^s v\, \pi^* \varphi) \\
& = (\bar{u}^s \bar{v}) \sum_{a + b + c = k} \frac{k!}{a!b!c!} (\partial^a_x u^s)(\partial_x^b v)(\partial_x^c \pi^* \varphi) \\
& = (\bar{u}^s \bar{v}) \sum_{a + b + c = k} \frac{k!}{a!b!c!} \left[ \sum_{r = 0}^a (s)_r u^{s-r} P^1_{a, r}(u) \right] \partial_x^b v \left[ \sum_{0 \leq |j| \leq c} \pi^*(\partial_{z_1}^{j_1} \partial_{z_2}^{j_2} \varphi) P^2_{c,j}(\pi_1, \pi_2) \right],
\end{split}
\end{equation*}
where \((s)_r\) denotes the falling factorial \(s(s-1)\cdots(s-r+1)\). Reordering,
\begin{equation*}
\partial_x^k \Phi = (\bar{u}^s \bar{v}) \sum_{0 \leq |j| \leq k} \sum_{r = 0}^{k - |j|} (s)_r u^{s-r} \pi^*(\partial_{z_1}^{j_1} \partial_{z_2}^{j_2} \varphi) \!\!\!\!\!\! \sum_{\substack{a + b + c = k \\ a \geq r,\, b \geq 0,\, c \geq |j|}}\!\!\!\! \frac{k!}{a!b!c!} \left[ P^1_{a, r}(u) P^2_{c,j}(\pi_1, \pi_2) \partial_x^b v \right].
\end{equation*}
Using the same argument we can compute the anti-holomorphic derivatives and obtain a similar expression for \(\partial_{\bar{x}}^k \partial_{x}^k \Phi\) which we can then evaluate at \(x = \bar{x} = 0\) and \(s = \sigma_{i, k}\). Defining \(p_{j, r}^{(l)}\) as the coefficients of \(y^l\) in the expression
\begin{equation} \label{eq:expansion}
\sum_{l \geq 0} p_{j, r}^{(l)}\, y^l = (-1)^{|j|} (\sigma_{i, k})_r \!\!\!\!\! \sum_{\substack{a + b + c = k \\ a \geq r,\, b \geq 0,\, c \geq |j|}}\!\!\!\! \frac{k!}{a!b!c!} \restr{\left[ P^1_{a, r}(u) P^2_{c,j}(\pi_1, \pi_2) \partial^b_x v \right]}{x = 0},
\end{equation}
where only a finite number of terms in \(y\) are non-zero. Indeed, \(\pi_t\) is a composition of point blow-ups, so in the chart \(\pi_1, \pi_2\) and the Jacobian are polynomials in \((x, y)\). Since \(\pi_t(E_i) = \{\mathbf{0}\}\), \(\pi_1\) and \(\pi_2\) are divisible by \(x\), so each coefficient of \(x^m\) in \(\pi^* f\), and hence in \(u\), involves only finitely many monomials of \(f\) and is a polynomial in \(y\). Then, 
\begin{equation*}
\begin{split}
\restr{(\partial_{\bar{x}}^k \partial_x^k \Phi)}{(0, y, 0, \bar{y}; \sigma_{i, k})} & = \sum_{0 \leq |j|, |J| \leq k}\! (-1)^{|j| + |J|} \restr{\partial_{z_1}^{j_1} \partial_{z_2}^{j_2} \partial_{\bar{z}_1}^{J_1} \partial_{\bar{z}_2}^{J_2} \varphi}{\mathbf{0}} \left( \sum_{r = 0}^{k - |j|} \sum_{l \geq 0} p_{j, r}^{(l)}\, y^l (1 - \lambda y)^{N_{i_3}(\sigma_{i, k} - r)} \right) \\
& \qquad \cdot \left( \sum_{R = 0}^{k - |J|} \sum_{L \geq 0} \overline{p}_{J, R}^{(L)}\, \bar{y}^L (1 - \bar{\lambda} \bar{y})^{N_{i_3}(\sigma_{i, k} - R)} \right).
\end{split}
\end{equation*}
If \(\delta^{(j, J)}_{\mathbf{0}}\) is the \((j, J)\)-th distributional derivative of the Dirac delta centered at \(\mathbf{0}\), it acts on any test function \(\varphi(z_1, z_2, \bar{z}_1, \bar{z}_2)\) according to the formula
\[
\langle \delta_{\mathbf{0}}^{(j, J)}, \varphi \rangle = (-1)^{|j|+|J|} \restr{\partial_{z_1}^{j_1} \partial_{z_2}^{j_2} \partial_{\bar{z}_1}^{J_1} \partial_{\bar{z}_2}^{J_2} \varphi}{\mathbf{0}}.
\]
Notice that the Dirac delta and its derivatives obtained in this context are always centered at the origin since \(\pi_t(E_i) = \{\mathbf{0}\}\). Therefore,
\begin{equation} \label{eq:after-delta}
\begin{split}
\restr{(\partial_{\bar{x}}^k \partial_x^k \Phi)}{(0, y, 0, \bar{y}; \sigma_{i, k})} & = \sum_{0 \leq |j|, |J| \leq k}\! \langle \delta^{(j, J)}_{\mathbf{0}}, \varphi \rangle \left( \sum_{r = 0}^{k - |j|} \sum_{l \geq 0} p_{j, r}^{(l)}\, y^l (1 - \lambda y)^{N_{i_3}(\sigma_{i, k} - r)} \right) \\
& \qquad \cdot \left( \sum_{R = 0}^{k - |J|} \sum_{L \geq 0} \overline{p}_{J, R}^{(L)}\, \bar{y}^L (1 - \bar{\lambda} \bar{y})^{N_{i_3}(\sigma_{i, k} - R)} \right).
\end{split}
\end{equation}
We continue now by substituting \eqref{eq:after-delta} in the integral for the residue \eqref{eq:integral-residue2} and integrating term by term, producing the following equality of distributions
\begin{equation} \label{eq:expression-residue}
\begin{split}
\Resi f^s_t & = \frac{- 2\pi \imath}{(k!)^2 N_i}\! \sum_{0 \leq |j|, |J| \leq k} \!\! \delta^{(j, J)}_{\mathbf{0}} \sum_{r = 0}^{k - |j|} \sum_{R = 0}^{k - |J|} \sum_{l, L \geq 0} p_{j, r}^{(l)}\, \overline{p}_{J, R}^{(L)} \\
& \qquad \cdot \int_{\CC} y^{\epsilon_{1, k} + l} \bar{y}^{\epsilon_{1, k} + L} (1 - \lambda y)^{\epsilon_{3, k} - \nu_{i_3} + 1 - N_{i_3}r} (1 - \bar{\lambda} \bar{y})^{\epsilon_{3, k} - \nu_{i_3} + 1 - N_{i_3}R} \dd y \dd \bar{y},
\end{split}
\end{equation}
with \(\epsilon_{m, k} := \epsilon_{i_m, k}\), since \eqref{eq:residue-numbers} are indexed by divisors. Notice that we must subtract \(\nu_{i_3} - 1\) from the exponents of the factors \((1 - \lambda y), (1 - \bar{\lambda} \bar{y})\) since the local component \((1 - \lambda y)^{\nu_{i_3} - 1}\) from \(\pi^* (\dd z_1 \wedge \dd z_2) \) gets expanded in \eqref{eq:expansion}. 

\jump

For \(\alpha, \beta, \alpha', \beta' \in \CC\) with \(n = \alpha' - \alpha \in \ZZ, m = \beta' - \beta \in \ZZ\), consider the following complex integral 
\[
R(\alpha', \beta', \alpha, \beta) = \int_{\CC} y^{\alpha'} \bar{y}^{\alpha} (1 - \lambda y)^{\beta'} (1 - \bar{\lambda} \bar{y})^\beta \dd y \dd \bar{y}.
\]
The integral is absolutely convergent for \(\operatorname{Re}(\alpha + \alpha' + \beta + \beta') < -2\), \(\operatorname{Re}(\alpha + \alpha') > -2\), and \(\operatorname{Re}(\beta + \beta') > -2\). Its analytic continuation is computed in \cite[Prop. 5.10]{Bla19}. We now need the following reformulation which makes the factors contributed by the holomorphic and anti-holomorphic parts of \(R(\alpha', \beta', \alpha, \beta)\) symmetric.

\begin{lemma}
With the previous notation,
\[
R(\alpha', \beta', \alpha, \beta) = - \frac{2 \imath \lambda^{-\alpha'-1} \bar{\lambda}^{-\alpha - 1}}{\cot(\pi \alpha') + \cot(\pi \beta')} \frac{\Gamma(\alpha' + 1) \Gamma(\beta' + 1)}{\Gamma(\alpha' + \beta' + 2)} \frac{\Gamma(\alpha + 1) \Gamma(\beta + 1)}{\Gamma(\alpha + \beta + 2)}.
\]
\end{lemma}
\begin{proof}
The equality follows from Euler's reflection formula for the Gamma function 
\[
\Gamma(1-z)\Gamma(z) = \frac{\pi}{\sin (\pi z)},
\]
and the equalities \(-\alpha' = 1 - (\alpha' + 1), -\beta' = 1 - (\beta' + 1), -\alpha' - \beta' - 1 = 1 - (\alpha' + \beta' + 2)\).
\end{proof}

Notice that since \(\alpha' - \alpha = n, \beta' - \beta = m \in \ZZ\) and \(\cot(\pi z)\) is 1-periodic, the factor involving the \(\cot\) functions only depends on \(\alpha \equiv \alpha' \pmod{\ZZ}\) and \(\beta \equiv \beta' \pmod{\ZZ}\).

\jump

In order to simplify further the expression for the residue of \(f^s_t\), which involves a sum of terms
\begin{equation} \label{eq:Rexpression}
    R(\epsilon_{1, k} + l,  \epsilon_{3, k} - \nu_{i_3} + 1 - N_{i_3}r, 
    \epsilon_{1, k} + L,
    \epsilon_{3, k} - \nu_{i_3} + 1 - N_{i_3}R),
\end{equation}
it is convenient to define the numbers 
\[
    Q_{l, r} = \frac{\Gamma((\epsilon_{1, k} + 1) + l)\,\Gamma((\epsilon_{3, k} + 1) - \nu_{i_3} + 1 - N_{i_3} r)}{\Gamma((\epsilon_{1, k} + \epsilon_{3, k} + 2) + l - \nu_{i_3} + 1 - N_{i_3} r)} \left(\frac{\Gamma(\epsilon_{1, k} + 1)\Gamma(\epsilon_{3, k} + 1)}{\Gamma(\epsilon_{1, k} + \epsilon_{3, k} + 2)}\right)^{-1},
\]
These can be expressed as
\[
    Q_{l, r} = \frac{(\epsilon_{1, k}+1)^{(l)} (\epsilon_{3, k}+1)^{(-\nu_{i_3} + 1 - N_{i_3} r)}}{(\epsilon_{1, k}+\epsilon_{3, k}+2)^{(l - \nu_{i_3} + 1 - N_{i_3} r)}},
\]
where
\begin{equation*}
    (z)^{(n)} = \frac{\Gamma(z+n)}{\Gamma(z)} 
    = \begin{cases}
        z (z+1) \cdots (z+n-1) & \text{if } n>0,\\
        1 & \text{if } n=0,\\
        \frac{1}{(z-1)\cdots (z+n)} & \text{if } n<0
    \end{cases}
\end{equation*}
is the rising factorial. For plane curves, residue numbers satisfy the relation \(\epsilon_{1, k} + \epsilon_{2, k} + \epsilon_{3, k} = -2 + k E_i^2\), see \cite[Lemma 5.3]{Bla19}. Therefore, assuming \(\sigma\) is non-resonant, the numbers \(Q_{l, r}\) are well-defined, and they are rational because \(\epsilon_{1, k}, \epsilon_{3, k} \in \QQ\). This allows us to factorize the Gamma functions in \eqref{eq:Rexpression} as
\begin{equation*} 
\begin{split}
    R(\epsilon_{1, k} + l, & \epsilon_{3, k} - \nu_{i_3} + 1 - N_{i_3}r, \epsilon_{1, k} + L, \epsilon_{3, k} - \nu_{i_3} + 1 - N_{i_3}R) = \\
     & = \frac{-2 \imath |\lambda|^{2(-\epsilon_{1, k} - 1)}}{\cot(\pi \epsilon_{1, k}) + \cot(\pi \epsilon_{3, k})} \left( \frac{\Gamma(\epsilon_{1, k} + 1)\Gamma(\epsilon_{3, k} + 1)}{\Gamma(\epsilon_{1, k} + \epsilon_{3, k} + 2)} \right)^2 \lambda^{-l} Q_{l, r}\, \bar{\lambda}^{-L} Q_{L, R}.
\end{split}
\end{equation*}
Merging this expression into \eqref{eq:expression-residue} yields
\begin{equation} \label{eq:expression-residue2}
\Resi f^s_t = B_i \sum_{0 \leq |j|, |J| \leq k} \!\! \delta^{(j, J)}_{\mathbf{0}} \left( \sum_{r = 0}^{k - |j|} \sum_{l \geq 0} p_{j, r}^{(l)} \lambda^{-l} Q_{l, r} \right) \left( \sum_{R = 0}^{k - |J|} \sum_{L \geq 0}\, \overline{p}_{J, R}^{(L)} \bar{\lambda}^{-L} Q_{L, R} \right)
\end{equation}
where
\begin{equation} \label{eq:Bi}
B_i = \frac{-4 \pi}{(k!)^2 N_i} \frac{|\lambda|^{2 (-\epsilon_{1, k} - 1)}}{\cot(\pi \epsilon_{1, k}) + \cot(\pi \epsilon_{3, k})} \left( \frac{\Gamma(\epsilon_{1, k} + 1)\Gamma(\epsilon_{3, k} + 1)}{\Gamma(\epsilon_{1, k} + \epsilon_{3, k} + 2)} \right)^2.
\end{equation}
We summarize the previous discussion in the following result.
\begin{theorem}[\cref{thm:A}] \label{thm:residue-formula}
    Let \(f_t : (\CC^2, \mathbf{0}) \longrightarrow (\CC, 0) \) be a \(\mu\)-constant family of plane branches. For each non-resonant candidate pole \(\sigma\), we have the equality of distributions
    \begin{equation} \label{eq:residue-formula}
        \Res_{s = \sigma} f_t^s = \sum_{\sigma_{i, k} = \sigma} B_i \!\! \sum_{0 \leq |\alpha|, |\beta| \leq k} \!\! A_{i, \alpha} \overline{A}_{i, \beta}\, \delta^{(\alpha, \beta)}_{\mathbf{0}},
    \end{equation}
    where \(B_i \in \CC\{t, \overline{t}\}\) is a unit if \(E_i\) is a rupture divisor and zero otherwise, and \(A_{i, \gamma} \in \CC\{t\}\) with \(\gamma \in \NN^2\).
\end{theorem}
\begin{proof}
Since the residues associated to non-rupture divisors vanish, see \cite[Thm. 5.11]{Bla19}, we set \(B_i = 0\) in this case. Hence, it is enough to sum all the residues associated to rupture divisors \(E_i\) at \(\sigma_{i, k}\), for all possible \(i \in I \) and \( k \in \ZZ_{\geq 0}\) such that \(\sigma_{i, k} = \sigma\). The result then follows from \eqref{eq:expression-residue2} if one defines
\begin{equation} \label{eq:residue-formula-A}
A_{i, \alpha} = \sum_{r = 0}^{k - |\alpha|} \sum_{l \geq 0} p_{\alpha, r}^{(l)} \lambda^{-l} Q_{l, r}.
\end{equation}
The last assertion follows from the facts that \(\lambda\) and \(p_{\alpha, r}^{(l)}\) are both defined over \(\CC\{t\}\) and \(\lambda\) is a unit, since the embedded resolutions \(\pi_t\) of the fibers \(\{f_t = 0\}\) are part of an equiresolution of the family.
\end{proof}

\subsection{Stratification by the poles} \label{sec:stratification}

The goal of this section is to show that the series \(A_{i, \alpha}\) define the stratification of the parameter space by the poles of the complex zeta function. When \(\sigma\) is the candidate of a single rupture divisor, that is, \(\sigma = \sigma_{i, k}\) for a single \(i \in I\), this follows directly from \eqref{eq:residue-formula} and \cref{prop:topological-poles}. However, due to potential cancellations in \eqref{eq:residue-formula}, this is not clear in general. 

\jump

Using the notation from \cref{sec:plane-curves}, the semigroup \(\Gamma_i\) of the divisorial valuation associated to the rupture divisor \(E_i = E_{j_i}\) is minimally generated by \(\Gamma_i = \langle\, \overline{m}_j n_{j+1} \cdots n_i\ |\ j = 0, \dots, i\, \rangle\), and has conductor
\[
c(\Gamma_i) = n_i \overline{m}_i - m_i - n_1 \cdots n_i + 1.
\]
From here on \(i\) will denote the index of the rupture divisor \(E_i = E_{j_i}\).

\begin{lemma} \label{lemma:congruence}
For each \(k \in \mathbb{Z}_{\geq 0}\), there exist unique integers \(s_1, s_2 \in \mathbb{Z}_{\geq 0}\) with \(0 \leq s_1 < \overline{m}_i, 0 \leq s_2 < n_i\) such that
\[
    \nu_i + k \equiv -(n_i s_1 + \overline{m}_i s_2) \pmod{n_i \overline{m}_i}.
\]
Moreover, if \(k \not\in \Gamma_i\), then \(s_2 / n_i + s_1 / \overline{m}_i < 1\).
\end{lemma}
\begin{proof}
Write \(k = c(\Gamma_i) - r - 1\) for some \(r \in \mathbb{Z}\), possibly negative. Then,
\begin{equation*}
\nu_i + k = m_i + n_1 \cdots n_i + c(\Gamma_i) - 1 - r = n_i \overline{m}_i - r.
\end{equation*}
We can now choose \(\alpha \in \mathbb{Z}_{\geq 0}\) such that 
\[
\nu_i + k = (\alpha + 1) n_i \overline{m}_i - (r + \alpha {n_i} \overline{m}_i),
\] 
and \(r + \alpha {n_i} \overline{m}_i \geq c(\Gamma_i)\), therefore, \(r + \alpha n_i \overline{m}_i \in \Gamma_i\). Define \(\bar{r} = r + \alpha {n_i} \overline{m}_i\). 

\jump

Since the semigroups of rupture divisorial valuations satisfy \(\Gamma_i = n_i \Gamma_{i-1} + \langle\overline{m}_i\rangle \), we can write \(\bar{r} = n_i s'_1 + \overline{m}_i s_2\), with \(s'_1 \geq 0\) and \( 0 \leq s_2 < n_i\) unique. Thus, there is a unique \(s_1 < \overline{m}_i\) such that \(s'_1 = s_1 + \beta \overline{m}_i, \beta \in \mathbb{Z}_{\geq 0}\), and first part follows.

\jump

For the second part, assume \(k \not\in \Gamma_i\). Then, \(k = c(\Gamma_i) - r - 1 \geq 0\) now with \(r \in \Gamma_i\), since the semigroup of plane branches is symmetric \cite{Kun70}. In particular, \(r < c(\Gamma_i) < n_i \overline{m}_i\). Since \(r \in \Gamma_i\) and \(\nu_i + k = n_i \overline{m}_i - r\), one can take \(\alpha = 0\) and \(\bar{r} = r\) in the previous argument. Writing \(r = n_i s_1 + \overline{m}_i s_2\) with \(s_1 \in \Gamma_{i-1}\) and \(0 \leq s_2 < n_i\), one has \(n_i s_1 \leq r < n_i \overline{m}_i\), hence \(s_1 < \overline{m}_i\). Thus, no reduction of \(s_1\) is needed, and \(s_1, s_2\) are the integers of the first part, now with \(s_2 / n_i + s_1 / \overline{m}_i = r / (n_i \overline{m}_i) < 1\).
\end{proof}

Denote by \(\{x\} = x - \lfloor x \rfloor \) the fractional part of \(x \in \RR\). For the main result of this section it will be relevant to study the fractional parts of the residue numbers.

\begin{lemma} \label{lemma:fractional-1}
Let \(\sigma_{i, k}\) be a candidate pole at a rupture divisor \(E_i\). Then one has the identities,
\[
\{-\epsilon_{1, k}\} = \frac{s_2}{n_i}, \qquad \{-\epsilon_{2, k}\} = \frac{s_1}{\overline{m}_i}, \qquad \{-\epsilon_{3, k}\} = \left\{-\frac{s_2}{n_i} - \frac{s_1}{\overline{m}_i}\right\},
\]
where \(s_1, s_2 \in \mathbb{Z}_{\geq 0}\) are the unique integers from \cref{lemma:congruence}. Moreover, \(\sigma_{i, k}\) is non-resonant at \(E_i\) if and only if \(s_1 \neq 0\), \(s_2 \neq 0\), and \({s_2}/{n_i} + {s_1}/{\overline{m}_i} \neq 1\). In this case,
\[
\{-\epsilon_{1, k}\} + \{-\epsilon_{2, k}\} + \{-\epsilon_{3, k}\} \in \{1, 2\},
\]
and it equals 1 if and only if \(s_2 / n_i + s_1 / \overline{m}_i < 1\).
\end{lemma}
\begin{proof}
Let us compute first the fractional parts of \(-\epsilon_{1, k}\) and \(-\epsilon_{2, k}\) using \cref{lemma:congruence},
\begin{equation*}
\begin{split}
\{-\epsilon_{1, k}\} & = \{-N_{i_1} \sigma_{i, k} - \nu_{i_1} + 1\} = \left\{N_{i_1} \frac{\nu_i + k}{N_i}\right\} = \left\{-a_i \overline{\beta}_i \frac{n_i s_1 + \overline{m}_i s_2}{n_i \overline{\beta}_i} \right\} = \left\{ -\frac{a_i \overline{m}_i s_2}{n_i} \right\} \\
& = \left\{ -\frac{a_i(n_i n_{i-1} \overline{m}_{i-1} + q_i)s_2}{n_i}\right\} = \left\{ -\frac{s_2 a_i q_i}{n_i} \right\} = \left\{ -\frac{s_2(n_i b_i - 1)}{n_i} \right\} = \left\{ \frac{s_2}{n_i} \right\} = \frac{s_2}{n_i},\\
\{-\epsilon_{2, k}\} & = \{-N_{i_2} \sigma_{i, k} - \nu_{i_2} + 1\} = \left\{ N_{i_2}\frac{\nu_i + k}{N_i} \right\} = \left\{-(c_i n_{i-1} \overline{m}_{i-1} + d_i) e_{i-1} \frac{n_i s_1 + \overline{m}_i s_2}{n_i \overline{\beta}_i} \right\} \\
& = \left\{ -(c_i n_{i-1} \overline{m}_{i-1} + d_i) n_i \frac{s_1}{\overline{m}_i} \right\} = \left\{ -(c_i n_i n_{i-1} \overline{m}_{i-1} + q_i c_i - 1) \frac{s_1}{\overline{m}_i} \right\} \\
& = \left\{ -(c_i \overline{m}_i - 1) \frac{s_1}{\overline{m}_i} \right\} = \left\{ \frac{s_1}{\overline{m}_i} \right\} = \frac{s_1}{\overline{m}_i}.
\end{split}
\end{equation*}
Then, \(s_1, s_2 \neq 0\) if and only if \(\epsilon_{1, k}, \epsilon_{2, k} \not\in \ZZ\).  In order to compute \(\{ - \epsilon_{3, k} \}\), we can use the relation \(\epsilon_{1, k} + \epsilon_{2, k} + \epsilon_{3, k} + 2 - kE_i^2 = 0, \) to obtain 
\[
\{-\epsilon_{3, k}\} = \{\epsilon_{1, k} + \epsilon_{2, k}\} = \left\{-\frac{s_2}{n_i} - \frac{s_1}{\overline{m}_i}\right\}.
\]
Since \(0 \leq s_2 / n_i + s_1 / \overline{m}_i < 2\), it follows that \(\sigma_{i, k}\) is non-resonant if and only if \(s_1 \neq 0, s_2 \neq 0\) and \(s_2 / n_i + s_1 / \overline{m}_i \neq 1\). The last claim follows from the fact that if \(x \in (0, 2)\), then \(\{-x\} = 1 - x\), if \(x < 1\), and \(\{-x\} = 2 - x\), if \(x > 1\).
\end{proof}

The next result relates the fractional part of the residue numbers with the residue of the complex zeta function.

\begin{lemma} \label{lemma:positivity}
Let \(\sigma_{i, k}\) be a non-resonant candidate pole at \(E_i\). Let \(B_i \in \CC\{t, \bar{t}\}\) be as in \eqref{eq:Bi}. Then \(B_i\) is real-valued and non-zero, with \(B_i(t) > 0\), for all \(t \in D\), if \(\{-\epsilon_{1, k}\} + \{-\epsilon_{2, k}\} + \{-\epsilon_{3, k}\} = 1\), and \(B_i(t) < 0\), for all \(t \in D\), if \(\{-\epsilon_{1, k}\} + \{-\epsilon_{2, k}\} + \{-\epsilon_{3, k}\} = 2 \).
\end{lemma}
\begin{proof}
It follows from the definition in \eqref{eq:Bi} that \(B_i(t)\) is real-valued and non-zero since \(\sigma_{i, k}\) is non-resonant at \(E_i\). For the positivity of \(B_i(t)\), it is enough to show that
\[
\cot(\pi \epsilon_{1, k}) + \cot(\pi \epsilon_{3, k}) < 0.
\]
Since \(\arctan(x)\) is an odd, strictly increasing function, this is equivalent to
\[
\arctan(\cot(\pi \epsilon_{1, k})) < -\arctan(\cot(\pi \epsilon_{3, k})).
\]
Using the identity
\[
\frac{1}{\pi} \arctan(\cot(\pi x)) = \{-x\} - \frac{1}{2}, \quad x \in \RR \setminus \ZZ,
\]
the last inequality becomes
\begin{equation} \label{eq:lemma-1}
\{ -\epsilon_{1, k} \} + \{ -\epsilon_{3, k} \} < 1,
\end{equation}
since \(\epsilon_{1, k}, \epsilon_{2, k}, \epsilon_{3, k} \in \QQ \setminus \ZZ\) as \(\sigma_{i, k}\) is non-resonant at \(E_i\).  But \eqref{eq:lemma-1} follows from \(\{-\epsilon_{1, k}\} + \{-\epsilon_{2, k}\} + \{-\epsilon_{3, k}\} = 1\) in \cref{lemma:fractional-1}. The negative case follows by exactly the same argument.
\end{proof}

\begin{proposition} \label{prop:jumping}
Let \(\sigma_{i, k}\) be a non-resonant candidate pole at \(E_i\). If \(B_i(t) < 0\), then \(k \in \Gamma_i\) and \(-\sigma_{i, k}\) is a jumping number of \((C, \mathbf{0})\) contributed by \(E_i\).
\end{proposition}
\begin{proof}
The negativity of \(B_i(t)\) is equivalent to \(\{-\epsilon_{1, k}\} + \{-\epsilon_{2, k}\} + \{-\epsilon_{3, k}\} = 2\) by \cref{lemma:positivity}. This in turn is equivalent to \(s_2 / n_i + s_1 / \overline{m}_i > 1\) by \cref{lemma:fractional-1}. By \cref{lemma:congruence}, this implies that \(k \in \Gamma_i\), as claimed.

\jump

For the second part, define \(\rho = n_i s_1 + \overline{m}_i s_2 - n_i \overline{m}_i > 0\). We claim that \(\rho \not\in \Gamma_i\). Indeed, assume that \(\rho \in \Gamma_i\). Since \(\Gamma_i = n_i \Gamma_{i-1} + \langle \overline{m}_i \rangle\), \(\rho = n_i A + \overline{m}_i B\) with \(A, B \geq 0\). Reducing modulo \(n_i\), \(B \equiv s_2 \pmod{n_i}\), and since \(B \geq 0\) and \(0 \leq s_2 < n_i \), one has \(B = s_2 + n_i C\), with \(C \geq 0\). This means \(n_i A = \rho - \overline{m}_i B = n_i(s_1 - \overline{m}_i - \overline{m}_i C)\), i.e., \(A = s_1 - \overline{m}_i - \overline{m}_i C < 0\), a contradiction.

\jump

By symmetry of the semigroup \(\Gamma_i\) \cite{Kun70}, define \(\kappa = c(\Gamma_i) - \rho - 1 = n_i \overline{m}_i - \nu_i - \rho \in \Gamma_i\). Then, we claim that \(k = \kappa + \alpha n_i \overline{m}_i \) with \(\kappa < n_i \overline{m}_i\), and \(\alpha \in \mathbb{Z}_{\geq 0}\). By \cref{lemma:congruence}, \(\nu_i + k \equiv -\rho \pmod{n_i \overline{m}_i}\). Hence, \(k - \kappa \equiv 0 \pmod{n_i \overline{m}_i}\) and we can write \( k = \kappa + \alpha n_i \overline{m}_i \), with \(\alpha \in \ZZ\). Since \(\rho \geq 1\) and \(\nu_i \geq 1\), then \(\kappa < n_i \overline{m}_i\) follows from the definition. Thus, if \(\alpha \le -1\), we would get \(k < 0\), a contradiction. Hence, \(\alpha \in \mathbb{Z}_{\geq 0}\). 

\jump

Then, we can express the non-resonant \(-\sigma_{i, k}\) as
\begin{equation*}
\begin{split}
-\sigma_{i, k} & = \frac{\nu_i + k}{n_i \overline{\beta}_i} = \frac{\nu_i + \kappa + \alpha n_i\overline{m}_i}{n_i \overline{\beta}_i} = \frac{(\alpha + 1)n_i \overline{m}_i - \rho}{n_i \overline{\beta}_i} = \frac{(\alpha + 2)n_i \overline{m}_i - n_i s_1 - \overline{m}_i s_2}{n_i \overline{\beta}_i} \\
& = \frac{n_i(\overline{m}_i - s_1) + \overline{m}_i(n_i - s_2) + \alpha n_i \overline{m}_i}{n_i \overline{\beta}_i} = \frac{n_i s'_1 + \overline{m}_i s'_2 + \alpha n_i \overline{m}_i}{n_i \overline{\beta}_i},
\end{split}
\end{equation*}
where \(0 < s'_1 < \overline{m}_i\) and \(0 < s'_2 < n_i\). Moreover, notice that \(s'_2 / n_i + s'_1 / \overline{m}_i < 1\). The result follows now from the description of the jumping numbers of a plane branch in \cite{Naie09}, see also \cite{Sai00}, which we recall here for the convenience of the reader:
\[
\bigcup_{i = 1}^g \left\{ \frac{n_i \alpha + \overline{m}_i \beta + n_i \overline{m}_i \gamma}{n_i \overline{\beta}_i} \ \bigg| \alpha, \beta \in \mathbb{Z}_{\geq 1}, \gamma \in \mathbb{Z}_{\geq 0}, \frac{\beta}{n_i} + \frac{\alpha}{\overline{m}_i} < 1 \right\},
\]
where each set is contributed by a rupture divisor.

\end{proof}

\begin{theorem}[\cref{thm:B}] \label{thm:theorem-1}
    Let \(f_t, t \in D,\) be a \(\mu\)-constant family of plane branches. The strata of the parameter space \(D\) by the poles of the complex zeta function of \(f_t\) are analytically constructible sets given by the equations \(A_{i, \alpha}(t)\) from \eqref{eq:residue-formula} associated to non-resonant non-geometric candidate poles at the rupture divisors of a minimal embedded resolution of the family. Moreover, if \(f_t\) is defined over \(\QQ\{t\}\), resp. \(\QQ[t]\), then the stratification is defined over \(\QQ\{t\}\), resp. \(\QQ[t]\).
\end{theorem}
\begin{proof}
    It follows from \cite[Thm. 6.7]{Bla19} that the only possible poles are either non-resonant and associated to rupture divisors or negative integers contributed by the strict transform. Negative integers are always poles, so their strata are trivial. 
    
    \jump
    
    First, recall that non-resonant implies simple, so \(\sigma\) is a pole if and only if the residue at \(s = \sigma\) is non-zero. Therefore, by \cref{thm:residue-formula} the coefficient of \(\delta_{\mathbf{0}}^{(\alpha, \alpha)}\) is \(\sum_{i} B_i |A_{i, \alpha}|^2\). The Dirac deltas \(\delta_{\mathbf{0}}^{(\alpha, \beta)}\) are linearly independent; so the only possible problem is the sign of \(B_i(t)\). If \(B_i(t) > 0\), for all \(\sigma_{i, k} = \sigma, i \in I\), then there are no cancellations. The equations of the strata are given by \(A_{i, \alpha}(t)\) for \(\sigma_{i, k}\) non-geometric. By \cref{prop:topological-poles}, if \(\sigma_{i, k}\) is geometric, the residue along \(E_i\) does not vanish for any \(t \in D\). 
    
    \jump
    
    If \(B_i(t) < 0\), for some \(i \in I\), then \(B_i(t) < 0\) for all \(t \in D\) by \cref{lemma:positivity}, and it follows from \cref{prop:jumping}, applied to each \(f_t\), that \(-\sigma_{i, k}\) is a jumping number of \((X_t, \mathbf{0})\) contributed by \(E_i\), for every \(t \in D\). By definition of jumping numbers, for each \(t \in D\) there exists \(g_t \in \mathcal{O}_{\CC^2, \mathbf{0}}\) such that
    \[
        -\sigma_{i, k} = - \sigma_{i}(g_t) = \min_{j \in I} \left\{ \frac{\nu_j + v_j(g_t)}{N_j} \right\},
    \]
    where \(v_j\) is computed on the resolution of \(f_t\), and the minimum is attained at \(E_i\). Then \(\sigma_i(g_t)\) is the largest pole of \(\langle f_t^s, |g_t|^2 \varphi \rangle\), see the proof of \cite[Thm. 2.1]{ELSV04} or, more generally, \cite[Thm. 1.6]{DLY24}, hence a pole of \(Z_{f_t}(s)\). Therefore, the strata for these poles are also trivial.

    \jump

    The last statement follows from the fact that resolution of singularities does not require any field extension and all the transcendental numbers produced by integration can be factored out into \(B_i\). Moreover, if \(f_t\) is defined over \(\QQ[t]\), resolution of singularities is an algebraic procedure and the resulting objects, including the total transform, are defined over the localization \(\QQ[t]_u\), with \(u \in \QQ[t]\) having no zeros on \(D\). The last claim follows from multiplying the expressions for \(A_{i, \alpha}(t)\) in \eqref{eq:residue-formula-A} by a suitable power of \(u\), which does not change their zero sets in \(D\).
\end{proof}

The following result, announced in \cref{sec:topological}, on the set of topological poles of the complex zeta function is now a consequence of the proof of \cref{thm:theorem-1}.

\begin{corollary} \label{cor:corollary-1}
    The non-resonant geometric poles associated to rupture divisors of a minimal embedded resolution of \((C, \mathbf{0})\) are topological poles of the complex zeta function.
\end{corollary}
\begin{proof}
    A non-resonant geometric candidate \(\sigma_{i, k}\) associated to a rupture divisor has always non-zero local residue by \cref{prop:topological-poles}. If multiple non-resonant candidates associated to other rupture divisors are equal to \(\sigma\), either the signs of \(B_i(t)\) are all positive, in which case there can be no cancellations in \eqref{eq:residue-formula} and \(\sigma_{i, k}\) is a topological pole; or some \(B_i(t)\) is negative and \(\sigma_{i, k}\) is a jumping number and hence also a topological pole.
\end{proof}

\subsection{The Bernstein--Sato polynomial} \label{sec:bernstein-sato}

Denote by \(\mathcal{D}_{\CC^n, \mathbf{0}}\) the ring of differential operators with coefficients in \(\CC\{x\}\). For any non-constant \(f \in \CC\{x\}\), with \(f(\mathbf{0}) = 0\), the local Bernstein--Sato polynomial \(b_{f, \mathbf{0}} \in \CC[s]\) is the monic polynomial of minimal degree such that there exists \(P(s) \in \mathcal{D}_{\CC^n, \mathbf{0}}[s]\) with
\[
    P(s) f^{s+1} = b_{f, \mathbf{0}}(s) f^s,
\]
where \(P(s)\) is a polynomial in the variable \(s\) with coefficients being differential operators, which act on the symbol \(f^s\) by the usual product rule of differentiation. The roots of \(b_{f, \mathbf{0}}(s)\) are negative rational numbers \cite{Kas76} in the range \((-n, 0)\) \cite{Sai94} that are related to the poles of the complex zeta function by the identity
\begin{equation} \label{eq:integration-parts}
Z_f(s; \varphi) = \frac{1}{b_{f, \mathbf{0}}^2(s)} \int_{U} |f|^{2(s+1)} P^*(s) \overline{P}^*(s) \varphi\, \dd x \dd \bar{x}, \qquad \operatorname{Re}(s) > -1,
\end{equation}
where \(P^*(s)\) is the formal adjoint of \(P(s)\). Thus, one has the inclusion \(\textnormal{Poles}\, Z_{f}(s) \subset b^{-1}_{f,\mathbf{0}}(0) - \ZZ_{\geq 0}\), which is strict in general, see \cite{DLY24}. However, for plane curves we have the equality between the two sets, see \cite{Loe85}. In \cite{Lich89} a set of candidate roots of \(b_{f, \mathbf{0}}(s)\) in terms of an embedded resolution of the same form as \eqref{eq:candidate-poles} is given.

\jump

In the same way that we can study how the poles of \(Z_{f}(s)\) vary in a \(\mu\)-constant family, one can try to do the same for \(b_{f, \mathbf{0}}(s)\). For plane branches, we can study the latter problem using the results on the former. For \(n = 2\), if \(\sigma\) is a pole of \(Z_{f}(s)\) such that \(\sigma > -1\), then it is automatically a root of \(b_{f, \mathbf{0}}(s)\) by \eqref{eq:integration-parts}. 

\jump

Assume that the eigenvalues of the monodromy of \(f\) are pairwise different, i.e., the characteristic polynomial of the monodromy has simple roots. By \cite{Mal75}, \(\alpha \mapsto \exp(-2 \pi \imath \alpha)\) maps roots of \(b_{f, \mathbf{0}}(s)/(s+1)\) to eigenvalues of the monodromy, and two distinct roots differing by an integer give an eigenvalue of multiplicity at least two. Hence, under this assumption, no two roots of \(b_{f, \mathbf{0}}(s)\) differ by an integer. 

\jump

Conversely, Loeser proved in \cite{Loe85} that, for \(n = 2\), every root of \(b_{f, \mathbf{0}}(s)\) is a pole of \(Z_f(s)\). Combining both facts with \eqref{eq:integration-parts}, a number \(\sigma \in (-1, 0)\) is a root of \(b_{f, \mathbf{0}}(s)\) if and only if it is a pole of \(Z_f(s)\), and \(\sigma \in (-2, -1)\) is a root if and only if \(\sigma\) is a pole and \(\sigma + 1\) is not. Since, moreover, \(\textnormal{Poles}\, Z_f(s) = b^{-1}_{f, \mathbf{0}}(0) - \ZZ_{\geq 0}\), the stratification by the roots coincides with the stratification by the poles, and the following is a consequence of \cref{thm:theorem-1}.

\begin{corollary}[\cref{cor:C}] \label{cor:corollary-2}
    Let \(f_t, t \in D,\) be a \(\mu\)-constant family of plane branches such that the eigenvalues of the monodromy are pairwise different. The strata of the parameter space \(D\) by the roots of the Bernstein--Sato polynomial \(b_{f_t, \mathbf{0}}(s)\) are analytically constructible sets given by the equations \(A_{i, \alpha}(t)\) from \eqref{eq:residue-formula} associated to non-resonant non-geometric candidate poles at the rupture divisors of a minimal embedded resolution of the family. Moreover, if \(f_t\) is defined over \(\QQ\{t\}\), resp. \(\QQ[t]\), the stratification is defined over \(\QQ\{t\}\), resp. \(\QQ[t]\).
\end{corollary}

\begin{remark}
Similarly to \cref{sec:topological}, topological roots of the Bernstein--Sato polynomial of arbitrary plane curves are studied in \cite{Bla24}, where a similar set of non-resonant geometric roots is described. From this general result and the fact from \cite{Loe85} that, for plane curves, roots of the Bernstein--Sato polynomial always give poles of \(Z_{f}(s)\), one could also deduce \cref{cor:corollary-1}.
\end{remark}

It is relevant to mention that, in contrast to previous work on the constructibility of stratifications by the roots of the Bernstein--Sato polynomial \cite{Ley01}, our result is purely geometric and does not need the use of Gr\"obner bases. This allows us to compute the complete stratification for non-trivial examples.

\jump

A similar construction of the stratification by the roots of the Bernstein--Sato polynomial, using analytic techniques, of plane branches with \(g = 1\), i.e., one Puiseux pair, can be found in \cite{CN87}. In this case, the condition on the eigenvalues of the monodromy being pairwise different is always true. The \(\mu\)-constant families for \(g = 1\) considered in \cite{CN87} contain, up to analytic equivalence, every plane branch of the given topological type, so one obtains a stratification of the moduli space of such branches by \(b_{f,\mathbf{0}}(s)\). We will show an example where the same can be obtained for \(g > 1\) using our techniques.

\subsection{An example with two Puiseux pairs} \label{sec:example}

Consider the \(\mu\)-constant family \(f_t\) of plane branches with two Puiseux pairs
\begin{align*}
    f_t & = ( z_2^3-z_1^7 + t_1z_1^5z_2 + t_4z_1^6z_2 + t_2z_1^3z_2^2 + t_5z_1^4z_2^2 + t_8z_1^5z_2^2)^2 + (-z_1^5z_2^4 + t_{17}z_1^3z_2^5) \\
     & \quad \cdot ( \lambda + t_3z_1 + t_6z_1^2 + t_9z_1^3 + t_{11}z_1^4 + t_{13}z_1^5 \\
     & \qquad + t_7z_2 + t_{10}z_1z_2 + t_{12}z_1^2z_2 + t_{14}z_1^3z_2 + t_{15}z_1^4z_2 + t_{16}z_1^5z_2 )^2,
\end{align*}
with \(\lambda \neq 0\), which ensures that all the plane branches of the family have the same topological type. The semigroup is \(\Gamma = \langle 6, 14, 43 \rangle\) and \(\mu = 66\). Moreover, every plane branch with this semigroup appears as a member of this family, modulo an analytic change of variables \cite{TeiApp86}. This example has been obtained using the \(\mu\)-constant deformation of Teissier's monomial curve, \textit{loc. cit.}

\jump

The total transform and relative canonical divisor corresponding to the minimal embedded resolution are:
\begin{align*}
F_\pi & = 6E_0 + 12E_1 + 14E_2 + 28E_3 + 42E_4 + 43E_5 + 86E_6 + C', \\
K_{Y/\CC^2} & = E_0 + 2E_1 + 3E_2 + 6E_3 + 9E_4 + 10E_5 + 20E_6,
\end{align*}
and the only rupture divisors are \(E_4\) and \(E_6\). By \cite[Thm. 6.7]{Bla19}, apart from negative integers, only these contribute poles, with candidates \(-(10 + k)/42\) and \(-(21 + k)/86\), \(k \in \ZZ_{\geq 0}\). In this example, the eigenvalues of the monodromy are pairwise different, so the stratification by the roots of \(b_{f_t, \mathbf{0}}(s)\) coincides with the one given by the poles of \(Z_{f_t}(s)\), see \cref{cor:corollary-2}. Geometric candidates give trivial strata, see \cref{prop:topological-poles}, and resonant candidates are never poles. The remaining candidates are exactly six and all of them lie in \((-1, 0)\).

\jump

The stratification given by poles of the complex zeta function can be computed explicitly with the aid of the computer algebra software Magma \cite{Magma} and can be found in \cref{table:table1} below. In this example, the elements \(A_{i, \alpha}\) are polynomials in \(t_1, \dots, t_{17}\).

\begin{table}[htbp] 
    \centering
    \caption{Non-geometric non-resonant candidate poles \(\sigma_{i, k}\) of \(Z_{f_t}(s)\) for the family \(f_t\) above, together with generators of the ideal \((A_{i, \alpha}(t) \mid 0 \leq |\alpha| \leq k)\). The candidate \(\sigma_{i, k}\) is a pole of \(Z_{f_t}(s)\), and a root of \(b_{f_t, \mathbf{0}}(s)\), if and only if \(t\) does not lie in the common zero set of the listed generators.} \label{table:table1}
    \begin{equation*}\begin{array}{|c|c|l|}\hline
        i, k & \sigma_{i, k} & \qquad \qquad \qquad \qquad \qquad \qquad \qquad \textrm{Generators} \\\hline\hline
        4,1 & \scalebox{0.8}{$-\dfrac{11}{42}$} &
            \begin{aligned} \\[-4mm]
                {\scriptstyle 7}\,\lambda^2 - {\scriptstyle 32}\,t_1
            \\[-4mm]\null \end{aligned} \\\hline
        6,2 & \scalebox{0.8}{$-\dfrac{23}{86}$} &
            \begin{aligned} \\[-4mm]
                \tfrac{21}{106}\,\lambda^2 - t_1 + {\scriptstyle 10}\,t_{17}
            \\[-4mm]\null \end{aligned} \\\hline
        6,4 & \scalebox{0.8}{$-\dfrac{25}{86}$} &
            \begin{aligned} \\[-4mm]
                \tfrac{16709}{3952}\,\lambda^4 - \tfrac{1705}{52}\,\lambda^2t_1 + {\scriptstyle 55}\,\lambda^2t_{17} + {\scriptstyle 62}\,t_1^2 - {\scriptstyle 36}\,t_1t_{17} + {\scriptstyle 172}\,t_2 + {\scriptstyle 51}\,t_{17}^2
            \\[-4mm]\null \end{aligned} \\\hline
        \multirow{3.2}{*}{6, 8} & \multirow{3.2}{*}{\scalebox{0.8}{$-\dfrac{29}{86}$}} &
            \scalebox{0.9}{$\begin{aligned} \\[-4mm]
                &
                \tfrac{19}{20}\,\lambda^2 - {\scriptstyle 5}\,t_1 + {\scriptstyle 7}\,t_{17}
            \\[-4mm]\null \end{aligned}$}
            \\\cline{3-3}&&
            \scalebox{0.9}{$\begin{aligned} \\[-4mm]
                &
                \tfrac{13630435}{1098523}\,\lambda t_1^4 + \tfrac{467047334}{1098523}\,\lambda t_1^3t_{17} + {\scriptstyle 480}\,\lambda t_1^2t_2 - \tfrac{3874022595}{2197046}\,\lambda t_1^2t_{17}^2 - {\scriptstyle 356}\,\lambda t_1t_2t_{17}
                \\&
                +
                \tfrac{5412063993}{2197046}\,\lambda t_1t_{17}^3 + \tfrac{1805}{2}\,\lambda t_2^2 + {\scriptstyle 63}\,\lambda t_2t_{17}^2 - \tfrac{4085}{2}\,\lambda t_4 - \tfrac{2596751493}{2197046}\,\lambda t_{17}^4 + {\scriptstyle 4085}\,t_1t_3 - {\scriptstyle 5719}\,t_3t_{17}
            \\[-4mm]\null \end{aligned}$}
            \\\hline
        \multirow{9}{*}{6, 10} & \multirow{9}{*}{\scalebox{0.8}{$-\dfrac{31}{86}$}} &
            \scalebox{0.9}{$\begin{aligned} \\[-4mm]
                &
                \tfrac{3995}{2576}\,\lambda^4 - \tfrac{85}{7}\,\lambda^2t_1 + {\scriptstyle 17}\,\lambda^2t_{17} + \tfrac{70}{3}\,t_1^2 - {\scriptstyle 8}\,t_1t_{17} + \tfrac{172}{3}\,t_2 + \tfrac{37}{2}\,t_{17}^2
            \\[-4mm]\null \end{aligned}$}
            \\\cline{3-3}&&
            \scalebox{0.85}{$\begin{aligned} \\[-4mm]
                &
                \tfrac{429777408005}{11844}\,\lambda^3t_1^4 + \tfrac{3647628714011}{1974}\,\lambda^3t_1^3t_{17} + \tfrac{117141644738}{63}\,\lambda^3t_1^2t_2 - \tfrac{297773809963151}{1316}\,\lambda^3t_1^2t_{17}^2
                \\&
                - \tfrac{34245961432652}{105}\,\lambda^3t_1t_2t_{17} + \tfrac{630264933161584}{1175}\,\lambda^3t_1t_{17}^3 - \tfrac{63450936622439}{630}\,\lambda^3t_2^2 + \tfrac{21633577031681}{50}\,\lambda^3t_2t_{17}^2
                \\&
                - \tfrac{3115029799425}{14}\,\lambda^3t_4 - \tfrac{19049651661840493}{94000}\,\lambda^3t_{17}^4 + \tfrac{3115029799425}{7}\,\lambda^2t_1t_3 - {\scriptstyle 623005959885}\,\lambda^2t_3t_{17}
                \\&
                - \tfrac{48546436015}{282}\,\lambda t_1^5 - \tfrac{3413051002591}{423}\,\lambda t_1^4t_{17} - \tfrac{1205341830842}{141}\,\lambda t_1^3t_2 + \tfrac{430178284362973}{940}\,\lambda t_1^3t_{17}^2
                \\&
                + \tfrac{907751801071754}{2115}\,\lambda t_1^2t_2t_{17} - \tfrac{1523683785732289}{3525}\,\lambda t_1^2t_{17}^3 - \tfrac{170614605877}{5}\,\lambda t_1t_2^2 + \tfrac{2563704321053889}{2350}\,\lambda t_1t_2t_{17}^2
                \\&
                + {\scriptstyle 855106219450}\,\lambda t_1t_4 + \tfrac{11985165965479101}{47000}\,\lambda t_1t_{17}^4 + \tfrac{259690004495266}{225}\,\lambda t_2^2t_{17} - \tfrac{11792519325287903}{17625}\,\lambda t_2t_{17}^3
                \\&
                - {\scriptstyle 146589637620}\,\lambda t_4t_{17} + {\scriptstyle 1050559069610}\,\lambda t_5 - \tfrac{3066451980710861}{23500}\,\lambda t_{17}^5 - {\scriptstyle 1710212438900}\,t_1^2t_3
                \\&
                + {\scriptstyle 586358550480}\,t_1t_3t_{17} - {\scriptstyle 4202236278440}\,t_2t_3 - {\scriptstyle 1355954147985}\,t_3t_{17}^2
            \\[-4mm]\null \end{aligned}$}
            \\\hline
        \multirow{16}{*}{6, 16} & \multirow{16}{*}{\scalebox{0.8}{$-\dfrac{37}{86}$}} &
            \scalebox{0.8}{$\begin{aligned} \\[-4mm]
                &
                \tfrac{47}{46}\,\lambda^2 - {\scriptstyle 4}\,t_1 - {\scriptstyle 3}\,t_{17}
            \\[-4mm]\null \end{aligned}$}
            \\\cline{3-3}&&
            \scalebox{0.8}{$\begin{aligned} \\[-4mm]
                &
                {\scriptstyle 78}\,t_1^2 - {\scriptstyle 16615}\,t_1t_{17} - {\scriptstyle 16732}\,t_2 - \tfrac{46971}{2}\,t_{17}^2
            \\[-4mm]\null \end{aligned}$}
            \\\cline{3-3}&&
            \scalebox{0.8}{$\begin{aligned} \\[-4mm]
                &
                \tfrac{218646994}{3}\,\lambda t_1t_2^2 + \tfrac{1163206172893}{26}\,\lambda t_1t_2t_{17}^2 + \tfrac{114660692269042505}{36504}\,\lambda t_1t_{17}^4 + \tfrac{3532460286349}{117}\,\lambda t_2^2t_{17}
                \\&
                + \tfrac{14532274805354779}{4563}\,\lambda t_2t_{17}^3 + {\scriptstyle 28171377}\,\lambda t_4t_{17} - {\scriptstyle 37561836}\,\lambda t_5 + \tfrac{71560723589132075}{16224}\,\lambda t_{17}^5 + {\scriptstyle 18780918}\,t_1t_3t_{17}
                \\&
                + {\scriptstyle 150247344}\,t_2t_3 + {\scriptstyle 112685508}\,t_3t_{17}^2
            \\[-4mm]\null \end{aligned}$}
            \\\cline{3-3}&&
            \scalebox{0.8}{$\begin{aligned} \\[-4mm]
                &
                \tfrac{45810}{23}\,\lambda t_1t_2t_3t_{17}^2 - \tfrac{15630417660078}{10530301371173}\,\lambda t_1t_3t_4 + \tfrac{922193818339833523605}{4380605370407968}\,\lambda t_1t_3t_{17}^4 - \tfrac{8616768710043}{21060602742346}\,\lambda t_1t_6t_{17}
                \\& -
                \tfrac{17233537420086}{10530301371173}\,\lambda t_1t_7 + \tfrac{21408663140264655}{21060602742346}\,\lambda t_2^2t_3t_{17} + \tfrac{10096389267444023145}{47615275765304}\,\lambda t_2t_3t_{17}^3 - \tfrac{34467074840172}{10530301371173}\,\lambda t_2t_6
                \\& -
                \tfrac{53871010101207}{21060602742346}\,\lambda t_3t_4t_{17} + \tfrac{20283589074060}{10530301371173}\,\lambda t_3t_5 + \tfrac{1295007291335689786755}{4380605370407968}\,\lambda t_3t_{17}^5 - \tfrac{25850306130129}{10530301371173}\,\lambda t_6t_{17}^2
                \\& -
                \tfrac{25850306130129}{21060602742346}\,\lambda t_7t_{17} - \tfrac{14222480407774633336317238790}{2734586876127171611417859}\,t_1t_2^4 - \tfrac{1132193140551039511983574040551315}{106648888168959692845296501}\,t_1t_2^3t_{17}^2
                \\& -
                \tfrac{2781016157966764}{64555325797191}\,t_1t_2^2t_4 - \tfrac{24530763096676138647906412299396690845}{7394322913047872037273890736}\,t_1t_2^2t_{17}^4 - \tfrac{24827397776637423131}{839219235363483}\,t_1t_2t_4t_{17}^2
                \\& +
                \tfrac{1336203162377590}{1373517570153}\,t_1t_2t_5t_{17} - \tfrac{423447064225190631588015614018091993125465}{1297703671239901542541567824168}\,t_1t_2t_{17}^6 + \tfrac{13224647666008077}{42121205484692}\,t_1t_3^2t_{17}
                \\& +
                \tfrac{665124155748}{457839190051}\,t_1t_4^2 - \tfrac{3440735298305850524809543}{1571018408600440176}\,t_1t_4t_{17}^4 + \tfrac{840526056772797425}{8241105420918}\,t_1t_5t_{17}^3 + \tfrac{1466684035752}{457839190051}\,t_1t_8
                \\& -
                \tfrac{16028233287724809015767271221491381796156088305}{1619534181707397125091876644561664}\,t_1t_{17}^8 - \tfrac{922869705566529364237443177570335}{213297776337919385690593002}\,t_2^4t_{17}
                \\& -
                \tfrac{37199668972232820568439469511418041205}{16637226554357712083866254156}\,t_2^3t_{17}^3 - \tfrac{48939238268881310119}{2517657706090449}\,t_2^2t_4t_{17} + \tfrac{690114632574224}{1373517570153}\,t_2^2t_5
                \\& -
                \tfrac{245424316862220417200055459267136707243415}{865135780826601028361045216112}\,t_2^2t_{17}^5 + \tfrac{3220090009500234}{10530301371173}\,t_2t_3^2 - \tfrac{871283911949341964583331}{392754602150110044}\,t_2t_4t_{17}^3
                \\& +
                \tfrac{423364841282154085}{4120552710459}\,t_2t_5t_{17}^2 - \tfrac{4168287587210156497529582966941842375125399795}{404883545426849281272969161140416}\,t_2t_{17}^7 + \tfrac{4592805506111043}{10530301371173}\,t_3^2t_{17}^2
                \\& +
                \tfrac{498843116811}{457839190051}\,t_4^2t_{17} - \tfrac{536851844831554479998911}{174557600955604464}\,t_4t_{17}^5 + \tfrac{65573982020611018}{457839190051}\,t_5t_{17}^4 + \tfrac{1100013026814}{457839190051}\,t_8t_{17}
                \\& -
                \tfrac{2500857729631118500724672174780660766426607715}{179948242411933013899097404951296}\,t_{17}^9
            \\[-4mm]\null \end{aligned}$}
            \\\hline
    \end{array}\end{equation*}
\end{table}

\providecommand{\bysame}{\leavevmode\hbox to3em{\hrulefill}\thinspace}
\providecommand{\MR}{\relax\ifhmode\unskip\space\fi MR }
\providecommand{\MRhref}[2]{%
  \href{http://www.ams.org/mathscinet-getitem?mr=#1}{#2}
}
\providecommand{\href}[2]{#2}

\bibliographystyle{amsalpha}

\end{document}